\documentclass[a4paper,11pt]{amsproc}
\usepackage[T1]{fontenc}
\usepackage{lmodern}
\usepackage[a4paper,margin=25mm,headheight=14pt,footskip=10mm]{geometry}
\usepackage{fancyhdr}
\usepackage{amssymb,mathtools}
\usepackage{microtype}
\usepackage{xcolor}
\usepackage{tikz}
\usetikzlibrary{arrows.meta,positioning,calc}

\newtheoremstyle{plain}{}{}{\itshape}{}{\bfseries}{.}{5pt plus 1pt minus 1pt}{}
\newtheoremstyle{definition}{}{}{\normalfont}{}{\bfseries}{.}{5pt plus 1pt minus 1pt}{}
\newtheoremstyle{remark}{}{}{\normalfont}{}{\itshape}{.}{5pt plus 1pt minus 1pt}{}

\makeatletter
\renewenvironment{proof}[1][\proofname]{\par
  \pushQED{\qed}%
  \normalfont \topsep6\p@\@plus6\p@\relax
  \trivlist
  \item[\hskip\labelsep\itshape #1\@addpunct{.}]\ignorespaces
}{%
  \popQED\endtrivlist\@endpefalse
}
\makeatother

\usepackage[backref=section]{hyperref}
\usepackage{bookmark}
\usepackage[alphabetic]{amsrefs}

\renewcommand*{\PrintDOI}[1]{\href{https://doi.org/#1}{\nolinkurl{doi:#1}}}
\definecolor{citegreen}{rgb}{0,0.5,0.15}
\definecolor{urlgreen}{rgb}{0,0.35,0.15}
\definecolor{linkblue}{rgb}{0,0.4,1}
\definecolor{citebordergreen}{rgb}{0,0.9,0.37}

\hypersetup{colorlinks=true,
  linkbordercolor={0 0 1},
  linkcolor=blue,
  urlcolor=urlgreen,
  unicode=true,
  citecolor=citegreen,
  linkbordercolor={0 0.4 1},
  citebordercolor={0 0.9 0.37},
  pdftitle={A geometric account of the solution to the Dixmier unitarisability problem}}

\makeatletter
\let\originalbackout\Hy@backout
\renewcommand*{\Hy@backout}[1]{%
  \begingroup
    \ifnum\value{subsection}>0
      \edef\@currentlabel{\thesubsection}%
      \edef\@currentHref{subsection.\theHsubsection}%
    \else\ifnum\value{section}>0
      \edef\@currentlabel{\thesection}%
      \edef\@currentHref{section.\theHsection}%
    \else
      \def\@currentlabel{0}%
      \def\@currentHref{backref-introduction}%
    \fi\fi
    \originalbackout{#1}%
  \endgroup
}
\makeatother

\makeatletter
\AtBeginDocument{%
  \renewcommand*{\PrintBackRefs}[1]{%
    \@ifundefined{br@#1}{}{%
      \begingroup
        \hypersetup{linkcolor=blue}\color{blue}%
        \nobreakspace\ensuremath{\uparrow}\,\csname br@#1\endcsname
      \endgroup
    }%
  }%
}
\makeatother

\numberwithin{equation}{section}
\newtheorem{theorem}{Theorem}[section]
\newtheorem*{maintheorem}{Main theorem}
\newtheorem{proposition}[theorem]{Proposition}
\newtheorem{lemma}[theorem]{Lemma}

\theoremstyle{definition}

\newcommand{\C}{\mathbb C}
\newcommand{\R}{\mathbb R}

\newcommand{\E}{\mathbb E}
\newcommand{\Prob}{\mathbb P}
\newcommand{\one}{\mathbf 1}

\newcommand{\cB}{\mathcal B}
\newcommand{\cU}{\mathcal U}
\newcommand{\cW}{\mathcal W}
\newcommand{\norm}[1]{\left\lVert#1\right\rVert}
\DeclareMathOperator{\Tr}{Tr}
\DeclareMathOperator{\dist}{dist}
\DeclareMathOperator{\row}{row}
\DeclareMathOperator{\col}{col}
\DeclareMathOperator{\Ad}{Ad}

\makeatletter
\def\@adminfootnotes{%
  \let\@makefnmark\relax  \let\@thefnmark\relax
  \ifx\@empty\@date\else \@footnotetext{\@setdate}\fi
  \ifx\@empty\@subjclass\else \@footnotetext{\@setsubjclass}\fi
  \ifx\@empty\@keywords\else \@footnotetext{\@setkeywords}\fi
  \ifx\@empty\thankses\else \@footnotetext{%
    \def\par{\let\par\@par}\@setthanks}%
  \fi
}
\makeatother

\newcommand{\papertitle}{A geometric account of the solution to the Dixmier unitarisability problem}
\title{\papertitle}
\author{Vadim Alekseev}
\date{October 8, 2026, last revised \today}

\begin{document}
\begin{abstract}
This note presents a more geometric account of OpenAI's solution to the Dixmier unitarisability problem. Some parts of the original proof are reinterpreted using the existence of a positive divergence flow on a non-amenable group, and the randomised construction for operator norm control of the Markov operator with matrix coefficients is replaced by one coming from virtually free groups.
\end{abstract}
\maketitle\thispagestyle{empty}

\section*{Introduction}
\hypertarget{backref-introduction}{}
A representation $\pi:G\to\mathrm{GL}(H)$ on a complex Hilbert space is \emph{uniformly bounded} if $|\pi|:=\sup_{g\in G}\norm{\pi(g)}<\infty$, and \emph{unitarisable} if a bounded invertible operator $V$ makes $V\pi(g)V^{-1}$ unitary for every $g\in G$. A group is unitarisable if all its uniformly bounded Hilbert space representations are unitarisable. Sz.-Nagy's theorem on operators with uniformly bounded integer powers established the case $G=\mathbb Z$ \cite{sznagy}. Day and Dixmier extended the invariant-mean argument to amenable groups \cites{day,dixmier}; see also Nakamura--Takeda \cite{nt}. Dixmier immediately asked about the converse \cite{dixmier}*{\S\,5}.

OpenAI's preprint \cite{openai} proves this converse for discrete groups. The purpose of this note is to give a geometric account of its operator obstruction and a construction of the required positive matrix coefficients using free products of finite groups. We work throughout with countable discrete groups (since the reduction to the general case is straightforward) and prove the following statement. Together with the Day--Dixmier theorem~\cites{day,dixmier}, this characterises amenability among discrete groups.

\begin{maintheorem}
Every countable nonamenable discrete group is nonunitarisable.
\end{maintheorem}

The history of the problem involves several different ways of detecting nonunitarisability. Ehrenpreis and Mautner produced the first examples for $\mathrm{SL}_2(\R)$ in 1955 \cite{ehrenpreis}, with a detailed development by Kunze and Stein \cite{ks}. Explicit constructions for nonabelian free groups were obtained subsequently, including the analytic families of Pytlik and Szwarc \cite{ps}. Since unitarisability passes to subgroups, these results imply nonunitarisability for every group containing a nonabelian free subgroup. The remaining difficulty was to obtain an obstruction for general nonamenable groups, including those without such subgroups.

Later work developed quantitative criteria for unitarisability \cites{pisier98,pisier05}. Random-forest methods and Osin's constructions produced nonunitarisable groups without free subgroups \cites{em,osin}, while measurable-group techniques yielded results for wreath products, later extended to finite lamp groups by Alpeev \cites{monod,gl,mo,alpeev}. Further work connected unitarisability with fixed price and approximation properties, including for groups acting on finite-dimensional CAT$(0)$ cube complexes \cites{thom-forests,vergara}.

The analytic approaches closest to the present proof are Littlewood-function methods for amenability and unitarisability \cites{wysoczanski,bf,em}, later related to asymptotic Cheeger constants by Gerasimova, Gruber, Monod, and Thom \cite{ggmt}.

To prove the theorem, we choose a flow of positive divergence on a Cayley graph of the non-amenable group $G$. For each walk length $\ell$, we decompose the matrix-weighted right Markov operator as $\mathsf M_\ell=T_\ell+Q_\ell$. The operator $T_\ell$ collects the contributions of walks with non-positive total flow and $Q_\ell$ those of walks with positive total flow. Positive divergence makes the former rare at each initial vertex and the latter rare at each terminal vertex.

We use this sparsity to choose positive matrix coefficients of size $k_\ell$ for which the row norms of $T_\ell$ and the column norms of $Q_\ell$ stay uniformly bounded while the tracial $2$-norms $\norm{\mathsf M_\ell}_2$ tend to infinity. Write $U_\ell(g)=\lambda(g)\otimes\one_{k_\ell}$. A tracial estimate then shows that the distance from $T_\ell$ to the commutant $U_\ell(G)'$ tends to infinity. Yet the same sparsity gives a uniform bound on the operator norms of $D_\ell(g)=T_\ell-U_\ell(g)T_\ell U_\ell(g)^*$ for all $\ell$ and $g$. Hence the direct sum of the inner cocycles $D_\ell$ is bounded but non-inner. This yields a uniformly bounded nonunitarisable representation and also shows that $G$ is not deformation rigid in the sense of \cite{bot}.

\subsection*{AI assistance}
AI tools contributed to several stages of the work leading to this paper, starting with OpenAI's solution to the Dixmier unitarisability problem.

The author developed this exposition through interaction with GPT-6 Astra. The author proposed the geometric interpretation of the original proof, the operator-algebraic formulation of the relevant quantities and the use of group-theoretic constructions in place of random matrix methods. Astra made these ideas precise and worked out the construction in detail. The author wrote the explanations of the proof ideas and steps, edited the exposition and takes responsibility for the mathematical claims, references and final presentation.

\subsection*{Acknowledgements}
The author thanks Alon Dogon for pointing out that OpenAI's construction shows that every non-amenable group fails to be deformation rigid. The author also thanks Martin Finn-Sell, Maria Gerasimova, Narutaka Ozawa and Andreas Thom for valuable comments.

\section{Preliminaries and notation}
\noindent\textbf{Operator algebras.} Let $G$ be a countable discrete group, with identity $e$. Inner products are linear in the second variable. On $\ell^2(G)$ let
\begin{equation*}
 (\lambda(g)\xi)(x)=\xi(g^{-1}x),\qquad
 (\rho(g)\xi)(x)=\xi(xg),\qquad
 LG=\lambda(G)'',\quad RG=\rho(G)''=LG'.
\end{equation*}
The canonical traces on $LG$ and $RG$, the normalised matrix traces, and their tensor products are denoted by $\tau$:
\begin{equation*}
 \tau(X)=\langle\delta_e,X\delta_e\rangle,\qquad
 \tau(B)=\frac1k\Tr(B),\qquad
 \norm{A}_2=\tau(A^*A)^{1/2}.
\end{equation*}
Every element of $LG\,\overline\otimes\,M_k(\C)$, respectively $RG\,\overline\otimes\,M_k(\C)$, has a unique Fourier expansion converging in $L^2$:
\begin{equation}\label{eq:fourier}
 A=\sum_{g\in G}\lambda(g)\otimes A_g
 \quad\text{or}\quad
 A=\sum_{g\in G}\rho(g)\otimes A_g,
 \qquad \norm{A}_2^2=\sum_g\norm{A_g}_2^2.
\end{equation}
Put $H_k=\ell^2(G)\otimes\C^k$. Viewing $\delta_x$ as a map $\C\to\ell^2(G)$, define for $X\in\cB(H_k)$
\begin{equation*}
 \row_x(X)=(\delta_x^*\otimes \one_k)X,\qquad
 \col_x(X)=X(\delta_x\otimes \one_k).
\end{equation*}
For $A\in RG\,\overline\otimes\,M_k(\C)$, the trace identities give
\begin{equation}\label{eq:trace-row-column}
 \norm{A}_2^2
 =\tau\bigl(\row_e(A)\row_e(A)^*\bigr)
 =\tau\bigl(\col_e(A)^*\col_e(A)\bigr).
\end{equation}
Hence $\norm{A}_2\le\norm{\row_e(A)}$ and $\norm{A}_2\le\norm{\col_e(A)}$.

\noindent\textbf{Littlewood functions.} Recall that $f\in T^1(G)$ if $f(x^{-1}y)=u(x,y)+v(x,y)$ with
\begin{equation*}
 \norm{f}_{T^1}
 =\inf_{f(x^{-1}y)=u+v}\bigl(\alpha(u)+\gamma(v)\bigr)<\infty,
 \quad
 \alpha(u)=\sup_x\sum_y|u(x,y)|,\quad
 \gamma(v)=\sup_y\sum_x|v(x,y)|.
\end{equation*}
See \cite{ggmt}*{Definition 2.3 and Propositions 2.5--2.6}.
For a finitely supported $f$ and a decomposition $\rho(f)=T+Q$ with kernels $u,v$, Schur's test gives
\begin{equation*}
 \sup_g\norm{T-\lambda(g)T\lambda(g)^*}
 \le2\sqrt{\alpha(u)\gamma(v)}.
\end{equation*}
Indeed the difference has row bound $2\alpha(u)$ and, since it also equals $\lambda(g)Q\lambda(g)^*-Q$, column bound $2\gamma(v)$. Lemma~\ref{lem:walk-operator} gives the corresponding estimate for positive matrix coefficients.


\section{Positive and non-positive walks}
Let $G$ be a countable nonamenable discrete group. By the F\o lner criterion, there is a finite symmetric set $S\subset G\setminus\{e\}$ such that, with $d=|S|$,
\begin{equation*}
 h:=\inf_{\varnothing\ne F\subset G\text{ finite}}
 \frac{|\partial_E F|}{d|F|}>0,
 \qquad
 \partial_EF=\{(x,xs):x\in F,\ s\in S,\ xs\notin F\}.
\end{equation*}
Fix $0<\eta<\min(h,1)$ and set $\beta=\sqrt{1-\eta^2}$.

On the right Cayley graph, an antisymmetric flow gives a signed value to each oriented edge. Its integral along a walk changes sign under reversal. Positive divergence means that a random walk has positive expected flow at every step. Consequently, non-positive walks starting at a fixed vertex are rare; by reversal, positive walks ending at a fixed vertex are also rare. These are the two estimates that will control the two parts of the Markov operator.

\begin{lemma}[see {\cite{blps}*{Proposition 2.1}}]\label{lem:flow}
There is a real function $b$ on oriented Cayley edges satisfying
\begin{equation*}
 b(x,y)=-b(y,x),\qquad |b(x,y)|\le1,\qquad
 \frac1d\sum_{s\in S}b(x,xs)=\eta\quad(x\in G).
\end{equation*}
\end{lemma}
\begin{proof}
For a finite set $K\subset G$, form a network with a source, the vertices of $K$, and a sink. Give each source edge capacity $d\eta$, each orientation of an internal Cayley edge capacity one, and each boundary edge to the sink capacity one. A cut with source-side vertices $F\subseteq K$ has capacity
\[
 d\eta(|K|-|F|)+|\partial_E F|\ge d\eta|K|.
\]
The max-flow/min-cut theorem gives a flow saturating all source edges. Subtract opposite internal flows, extend antisymmetrically across the boundary, and set the remaining values to zero. The resulting function has modulus at most one and divergence $d\eta$ on $K$. A diagonal limit along a finite exhaustion of $G$ proves the assertion.
\end{proof}

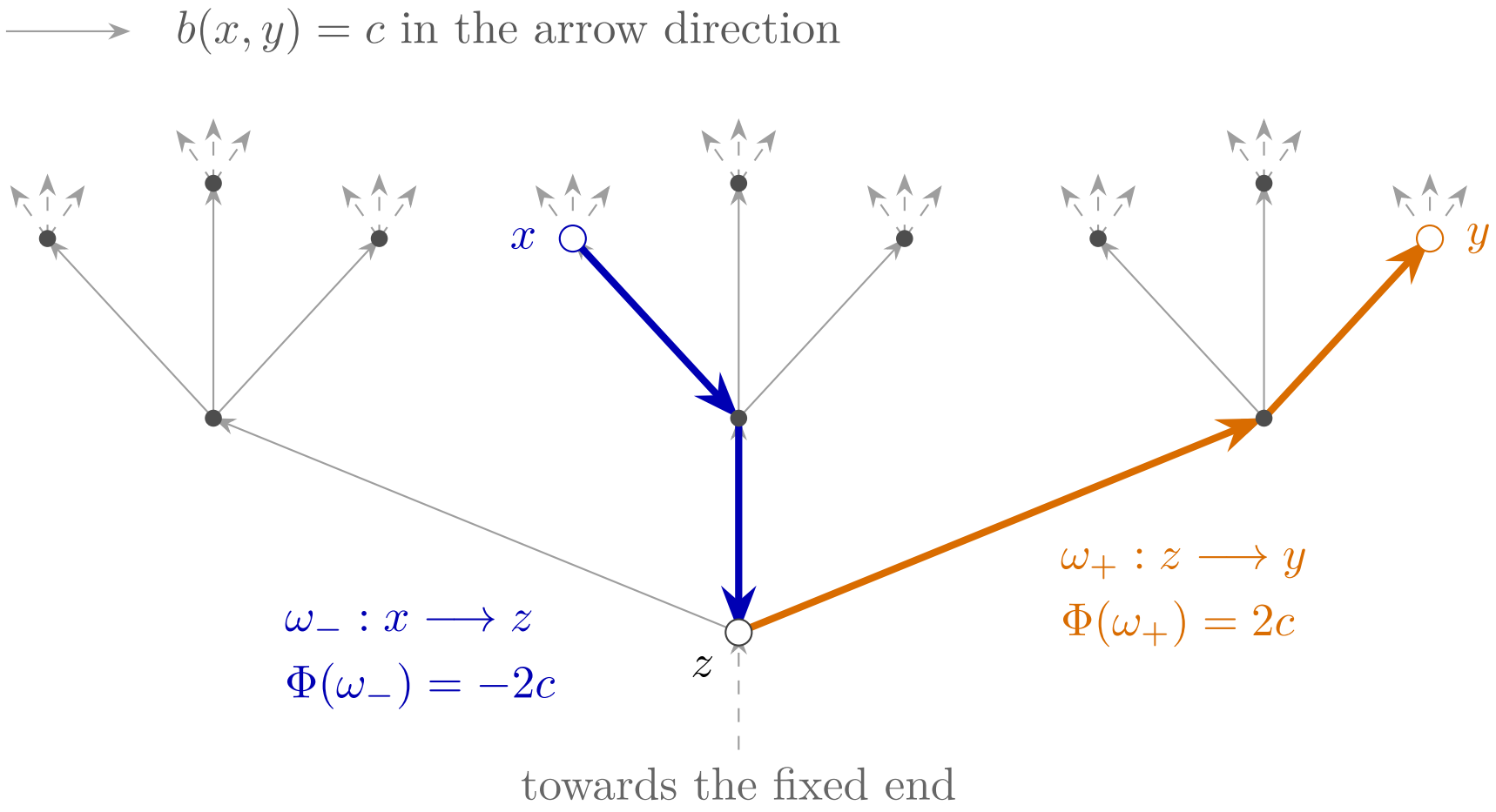
\begin{figure}[htbp]
\centering
\begin{tikzpicture}[x=1.05cm,y=1.05cm,>=Stealth,font=\small,
 flow/.style={draw=black!38,thin,->},
 walknegative/.style={draw=blue!70!black,line width=1.55pt,->},
 walkpositive/.style={draw=orange!85!black,line width=1.55pt,->},
 vertex/.style={circle,fill=black!70,inner sep=1.3pt}]
 \coordinate (p) at (0,-1.55);
 \coordinate (l) at (-3.8,0);
 \coordinate (o) at (0,0);
 \coordinate (r) at (3.8,0);
 \draw[flow,dashed] (0,-2.4)--(p);
 \node[anchor=north,text=black!60] at (0,-2.4) {towards the fixed end};
 \foreach \v in {l,o,r} {\draw[flow] (p)--(\v);}
 \foreach \prefix/\cx in {l/-3.8,o/0,r/3.8} {
   \foreach \j/\dx/\dy in {1/-1.2/1.3,2/0/1.7,3/1.2/1.3} {
     \coordinate (\prefix\j) at (\cx+\dx,\dy);
     \draw[flow] (\prefix)--(\prefix\j);
     \foreach \angle in {55,90,125} {
       \draw[flow,dashed] (\prefix\j)--++(\angle:0.47);
     }
     \node[vertex] at (\prefix\j) {};
   }
 }
 \draw[walknegative] (o1)--(o);
 \draw[walknegative] (o)--(p);
 \draw[walkpositive] (p)--(r);
 \draw[walkpositive] (r)--(r3);
 \foreach \v in {p,l,o,r} {\node[vertex] at (\v) {};}
 \node[circle,draw=blue!70!black,fill=white,inner sep=2pt] at (o1) {};
 \node[left=4pt,text=blue!70!black] at (o1) {$x$};
 \node[circle,draw=black!75,fill=white,inner sep=2pt] at (p) {};
 \node[below left=2pt] at (p) {$z$};
 \node[circle,draw=orange!85!black,fill=white,inner sep=2pt] at (r3) {};
 \node[right=4pt,text=orange!85!black] at (r3) {$y$};
 \node[align=left,text=blue!70!black,anchor=east] at (-1.2,-1.75)
   {$\omega_-:x\longrightarrow z$\\$\Phi(\omega_-)=-2c$};
 \node[align=left,text=orange!85!black,anchor=west] at (2.2,-1.3)
   {$\omega_+:z\longrightarrow y$\\$\Phi(\omega_+)=2c$};
 \draw[flow] (-5.3,2.8)--(-4.4,2.8);
 \node[anchor=west,text=black!65] at (-4.2,2.8) {$b(x,y)=c$ in the arrow direction};
\end{tikzpicture}
\caption{A fragment of the $4$-regular Cayley tree of $F_2$. Orient edges away from a fixed end and put $b(x,y)=c$ in that direction, where $0<c<1$ is a constant; then the normalised divergence is $c/2$. The blue walk goes against the flow and belongs to $\Omega_2^-$; the orange walk follows the flow and belongs to $\Omega_2^+$. Dashed edges continue the tree.}
\label{fig:walks}
\end{figure}

Let $\cW_\ell=S^{\times\ell}$, $n_\ell=d^\ell$, and $s_w=s_1\cdots s_\ell$ for $w=(s_1,\ldots,s_\ell)$. Write $\Omega_\ell$ for the set of length-$\ell$ walks. A walk $\omega=(x_0,\ldots,x_\ell)$ has initial vertex $o(\omega)=x_0$, terminal vertex $t(\omega)=x_\ell$, and word $w(\omega)\in\cW_\ell$, with $x_j=x_0s_1\cdots s_j$. Define
\begin{equation*}
 \Phi(\omega)=\sum_{j=1}^{\ell}b(x_{j-1},x_j),\qquad
 \Omega_\ell^- =\{\Phi\le0\},\qquad
 \Omega_\ell^+ =\{\Phi>0\}.
\end{equation*}
Thus $\Omega_\ell=\Omega_\ell^-\sqcup\Omega_\ell^+$. Figure~\ref{fig:walks} shows the two kinds of walks inside a Cayley graph. For $E\subseteq\Omega_\ell$, use the endpoint fibres
\[
 E_x^o=\{\omega\in E:o(\omega)=x\},\qquad
 E_y^t=\{\omega\in E:t(\omega)=y\}.
\]

We now show that the proportion of walks with non-positive total flow is negligible.

\begin{proposition}\label{prop:walks}
For every $\ell\ge1$ and $x,y\in G$,
\begin{equation*}
 |(\Omega_\ell^-)_x^o|\le n_\ell\beta^\ell,\qquad
 |(\Omega_\ell^+)_y^t|\le n_\ell\beta^\ell.
\end{equation*}
In particular, both quantities are at most $r_\ell:=\lceil n_\ell\beta^\ell\rceil$, and $r_\ell/n_\ell\to0$.
\end{proposition}
\begin{proof}
For the uniform random walk starting at $x$, put $Z_j=b(X_{j-1},X_j)$. Then $|Z_j|\le1$ and $\E[Z_j\mid\mathcal F_{j-1}]=\eta$. With $u=\operatorname{arctanh}\eta$, convexity gives
\[
 e^{-uz}\le\cosh u-z\sinh u\quad(-1\le z\le1),\qquad
 \E[e^{-uZ_j}\mid\mathcal F_{j-1}]\le\beta.
\]
Iterating and applying Markov's inequality yields
\begin{equation*}
 \Prob_x\{\Phi\le0\}\le\E_xe^{-u\Phi}\le\beta^\ell.
\end{equation*}
There are $n_\ell$ equally likely walks starting at $x$, proving the first estimate. Reversal maps positive walks ending at $y$ bijectively to strictly negative walks starting at $y$, proving the second. Finally,
$r_\ell/n_\ell\le\beta^\ell+d^{-\ell}\to0$.
\end{proof}

For $\mu=d^{-1}\one_S$, the decomposition $\Omega_\ell=\Omega_\ell^-\sqcup\Omega_\ell^+$ gives
\[
 \mu^{*\ell}(x^{-1}y)=m_\ell^-(x,y)+m_\ell^+(x,y),\qquad
 m_\ell^\pm(x,y)=\frac{|(\Omega_\ell^\pm)_x^o\cap(\Omega_\ell^\pm)_y^t|}{n_\ell}.
\]
Proposition~\ref{prop:walks} says precisely that
\begin{equation*}
 \alpha(m_\ell^-)\le\beta^\ell,\qquad
 \gamma(m_\ell^+)\le\beta^\ell,\qquad
 \norm{\mu^{*\ell}}_{T^1}\le2\beta^\ell.
\end{equation*}

\section{Controlled matrix coefficients from free products}
We construct positive matrix coefficients whose small partial sums have uniformly bounded operator norm, while their total squared tracial $2$-norm can grow. The construction starts with averaging projections for the cyclic factors of a free product, passes to a finite quotient preserving short words, and compresses away a small spectral subspace. Fix the absolute constant $C_0=8\sqrt2$.

\begin{lemma}\label{lem:matrices}
Let $n\ge2$ and $r\ge1$ be integers. There are an integer $k\ge1$ and positive matrices $B_1,\ldots,B_n\in M_k(\C)$ such that
\begin{equation*}
 \norm{\sum_{i\in J}B_i}\le C_0\quad
 \bigl(J\subseteq\{1,\ldots,n\},\ |J|\le2r\bigr),
 \qquad \tau(B_i^2)\ge\frac1{2r}\quad(1\le i\le n).
\end{equation*}
\end{lemma}

We recall two standard facts about free products used in the proof. For $n,q\ge2$, let
\begin{equation*}
 \Gamma=H_1*\cdots*H_n,\qquad H_i\cong C_q,
 \qquad p_i=\frac1q\sum_{h\in H_i}\lambda_\Gamma(h)\in L\Gamma.
\end{equation*}
Here $C_q$ is the cyclic group of order $q$, and $\tau_\Gamma$ is the canonical trace on $L\Gamma$. Each $p_i$ is the orthogonal projection onto the $H_i$-invariant vectors, and
\begin{equation*}
 p_i^2=p_i=p_i^*,\qquad
 \tau_\Gamma(p_i^2)=\tau_\Gamma(p_i)=\frac1q.
\end{equation*}

\begin{lemma}\label{lem:free-bound}
For every nonempty $J\subseteq\{1,\ldots,n\}$ with $s=|J|\le q$,
\begin{equation*}
 \norm{\sum_{i\in J}p_i}
 \le\frac{s}{q}+\frac{2\sqrt{s(q-1)}}q+\frac{q-1}{q}<4.
\end{equation*}
\end{lemma}
\begin{proof}
Put $a_i=p_i-q^{-1}\one$. The length-one free-product estimate of Ricard--Xu \cite{rx}*{Lemmas 2.1--2.3 and Corollary 2.4} gives, since $a_i=a_i^*$ and $\tau_\Gamma(a_i)=0$,
\[
 \norm{\sum_{i\in J}a_i}
 \le\max_{i\in J}\norm{a_i}
     +2\left(\sum_{i\in J}\tau_\Gamma(a_i^2)\right)^{1/2}.
\]
Here $\norm{a_i}=(q-1)/q$ and $\tau_\Gamma(a_i^2)=(q-1)/q^2$. Adding the scalar term $s/q$ proves the lemma.
\end{proof}

\begin{proof}[Proof of Lemma~\ref{lem:matrices}]
Set $q=2r$, $p=\min(q,n)$ and $M=\binom np$. Choose
\begin{equation*}
 t=\left\lceil\log_2(4qM)\right\rceil,
 \qquad M2^{-t}\le\frac1{4q}.
\end{equation*}
The group $\Gamma=H_1*\cdots*H_n$ is residually finite \cite{gruenberg}*{Theorem 4.1, Corollary (ii)}, so there is a finite quotient $F$ such that the quotient map is injective on all words in the syllable length at most $t$. On $\ell^2(F)$ define
\begin{equation*}
 P_i=\frac1q\sum_{h\in H_i}\lambda_F(\varphi(h)),
 \qquad S_J=\sum_{i\in J}P_i\quad(|J|=p).
\end{equation*}
Thus $P_i$ is a projection and $\tau(P_i)=1/q$, where $\tau$ is the normalised trace in the regular representation of $F$.

All summands of $(\sum_{i\in J}p_i)^t$ map injectively to the quotient. Since the normalised trace in the regular representation of a finite group is the coefficient of the identity, Lemma~\ref{lem:free-bound} gives
\begin{equation*}
 \tau(S_J^t)
 =\tau_\Gamma\left(\left(\sum_{i\in J}p_i\right)^t\right)
 \le4^t.
\end{equation*}
For each $p$-element set $J$, let $Q_J=\one_{(8,\infty)}(S_J)$ be the spectral projection for eigenvalues greater than 8. Positivity gives
\( \tau(Q_J)\le8^{-t}\tau(S_J^t)\le2^{-t}\). Letting $E=\bigvee_{|J|=p}Q_J$ be the orthogonal projection onto the sum of their ranges, and putting $R=1-E$, we get \(\delta:=\tau(E)\le M2^{-t}\le\frac1{4q}\). The range of $R$ lies in the spectral subspace of every $S_J$ for eigenvalues at most 8. Hence for $|J|\le p$ we get \(R S_JR\le8R\). Define \(B_i=\sqrt2\,(RP_iR)|_{R\ell^2(F)}\); the estimate on the norm follows.

It remains to estimate the tracial mass after compression. For $P=P_i$, we have
\begin{align*}
 \tau((RPR)^2)
 =\tau(P)-2\tau(PE)+\tau(PEPE)
 \ge\frac1q-2\delta.
\end{align*}
Indeed $0\le\tau(PE)\le\tau(E)$ and
$\tau(PEPE)=\tau((EPE)^2)\ge0$. The normalised trace on the compressed space is $\tau'=\tau/\tau(R)$. Therefore
\begin{equation*}
 \tau'(B_i^2)
 =\frac{2\tau((RP_iR)^2)}{1-\delta}
 \ge\frac{2(1/q-2\delta)}{1-\delta}
 \ge\frac1q=\frac1{2r}.
\end{equation*}
\end{proof}

\section{Decomposing the matrix-weighted Markov operator}
Fix $\ell$ and write $n=n_\ell$, $r=r_\ell$. Apply Lemma~\ref{lem:matrices} with the words $w\in\cW_\ell$ as labels, obtaining $B_w\in M_k(\C)$. The unnormalised right Markov operator with coefficients $(B_w)$ is defined as
\begin{equation*}
 \mathsf M_\ell=\sum_{w\in\cW_\ell}\rho(s_w)\otimes B_w
 \in RG\,\overline\otimes\,M_k(\C).
\end{equation*}
For $E\subseteq\Omega_\ell$, let
\begin{equation*}
 \mathsf M_\ell(E)=\sum_{\omega\in E}
 (\delta_{o(\omega)}\delta_{t(\omega)}^*)\otimes B_{w(\omega)}.
\end{equation*}
These sums converge strongly: each vertex is the initial or terminal vertex of $n$ walks, and all partial sums have norm at most $\sum_w\norm{B_w}$. In particular $\mathsf M_\ell(\Omega_\ell)=\mathsf M_\ell$. The decomposition into non-positive and positive walks gives
\begin{equation}\label{eq:tensor-operators}
 T_\ell=\mathsf M_\ell(\Omega_\ell^-),\qquad
 Q_\ell=\mathsf M_\ell(\Omega_\ell^+),\qquad
 \mathsf M_\ell=T_\ell+Q_\ell.
\end{equation}
The sums retain the individual walks, including distinct walks with the same endpoints.

The next lemma converts sparsity at both endpoints into an operator norm bound. The factorisation through the walk space applies Lemma \ref{lem:matrices} separately at initial and terminal vertices.

\begin{lemma}\label{lem:walk-operator}
Let $E\subseteq\Omega_\ell$ satisfy $|E_x^o|,|E_y^t|\le2r$ for all $x,y$. For any function $\varepsilon:E\to\C$ with $|\varepsilon|\le1$,
\begin{equation}\label{eq:walk-operator-bound}
 \left\Vert\sum_{\omega\in E}\varepsilon(\omega)
 (\delta_{o(\omega)}\delta_{t(\omega)}^*)\otimes B_{w(\omega)}\right\Vert\le C_0.
\end{equation}
\end{lemma}
\begin{proof}
On the walk space $\ell^2(E)\otimes\C^k$, define
\[
 \begin{aligned}
 (F\xi)(\omega)&=B_{w(\omega)}^{1/2}\xi(t(\omega)),\\
 (D_\varepsilon\zeta)(\omega)&=\varepsilon(\omega)\zeta(\omega),\\
 (S\zeta)(x)&=\sum_{\omega\in E_x^o}B_{w(\omega)}^{1/2}\zeta(\omega).
 \end{aligned}
\]
At either endpoint, distinct walks have distinct words. Thus Lemma \ref{lem:matrices}  gives
\[
 \norm{F\xi}^2
 =\sum_y\left\langle\xi(y),
 \left(\sum_{\omega\in E_y^t}B_{w(\omega)}\right)\xi(y)\right\rangle
 \le C_0\norm{\xi}^2,
 \qquad \norm{S}\le\sqrt{C_0}.
\]
The operator in \eqref{eq:walk-operator-bound} equals $SD_\varepsilon F$, so its norm is at most $C_0$.
\end{proof}

We now use sparsity to bound the norms of the rows of $T_\ell$ and the columns of $Q_\ell$, as well as the displacement of $T_\ell$ under conjugation.

\begin{proposition}\label{prop:uniform}
With $U_k(g)=\lambda(g)\otimes \one_k$, the operators \eqref{eq:tensor-operators} satisfy
\begin{equation*}
 \sup_x\norm{\row_x(T_\ell)}\le C_0,\qquad
 \sup_y\norm{\col_y(Q_\ell)}\le C_0,\qquad
 \sup_g\norm{T_\ell-U_k(g)T_\ell U_k(g)^*}\le C_0.
\end{equation*}
\end{proposition}
\begin{proof}
The operators
$(\delta_x\delta_x^*\otimes \one_k)T_\ell
=\mathsf M_\ell((\Omega_\ell^-)_x^o)$ and
$Q_\ell(\delta_y\delta_y^*\otimes \one_k)
=\mathsf M_\ell((\Omega_\ell^+)_y^t)$
involve at most $r$ walks each. Lemma~\ref{lem:walk-operator} gives the first two bounds.

Left translation acts on walks by $g\omega=(gx_0,\ldots,gx_\ell)$ and preserves their words. Hence
\[
 U_k(g)T_\ell U_k(g)^*=\mathsf M_\ell(g\Omega_\ell^-).
\]
The difference is supported on $E=\Omega_\ell^-\mathbin{\triangle}g\Omega_\ell^-$, with coefficients $\pm1$. At an initial vertex, $E$ is contained in $\Omega_\ell^-\cup g\Omega_\ell^-$; at a terminal vertex, use
$E=\Omega_\ell^+\mathbin{\triangle}g\Omega_\ell^+\subseteq\Omega_\ell^+\cup g\Omega_\ell^+$.
Proposition~\ref{prop:walks} therefore bounds both endpoint fibres by $2r$. Apply Lemma~\ref{lem:walk-operator}.
\end{proof}

We now record the growing 2-norm estimate on our Markov operators.

\begin{proposition}\label{prop:growth}
For the same operators,
\begin{equation*}
 \norm{\mathsf M_\ell}_2^2\ge\frac{n_\ell}{2r_\ell}\longrightarrow\infty.
\end{equation*}

\end{proposition}
\begin{proof}
By the $L^2$ Fourier decomposition \eqref{eq:fourier},
\begin{equation*}
 \norm{\mathsf M_\ell}_2^2
 =\sum_{s_w=s_u}\tau(B_wB_u)
 \ge\sum_w\tau(B_w^2)\ge\frac{n_\ell}{2r_\ell}.
\end{equation*}
The cross terms are nonnegative because
$\tau(B_wB_u)=\tau(B_w^{1/2}B_uB_w^{1/2})\ge0$.
Now apply Proposition~\ref{prop:walks}.
\end{proof}

\section{Separation from the commutant and the bounded cocycle}
The trace converts the local row and column bounds into a distance estimate from the commutant.

\begin{lemma}\label{lem:distance}
Suppose $A\in RG\,\overline\otimes\,M_k(\C)$ and $A=T+Q$, with $T,Q\in\cB(H_k)$. For every $C\in RG\,\overline\otimes\,M_k(\C)$,
\begin{equation*}
 \norm{A}_2\le\norm{\row_e(T)}+\norm{\col_e(Q)}+2\norm{T-C}.
\end{equation*}
Consequently,
\begin{equation*}
 \dist(T,RG\,\overline\otimes\,M_k(\C))\ge\frac12\left(\norm{A}_2-\norm{\row_e(T)}-\norm{\col_e(Q)}\right).
\end{equation*}
\end{lemma}
\begin{proof}
Set $B=T-C$. Both $C$ and $A-C$ lie in $RG\,\overline\otimes\,M_k(\C)$. Equation~\eqref{eq:trace-row-column} gives
\[
 \norm{C}_2\le\norm{\row_e(C)}\le\norm{\row_e(T)}+\norm{B},
 \qquad
 \norm{A-C}_2\le\norm{\col_e(A-C)}\le\norm{\col_e(Q)}+\norm{B}.
\]
Apply the triangle inequality to $A=C+(A-C)$ in $L^2(RG\,\overline\otimes\,M_k(\C),\tau)$, and take the infimum over $C$.
\end{proof}

For a unitary representation $U:G\to\mathcal U(H)$, an operator cocycle is a map $D:G\to\cB(H)$ satisfying
$D(gh)=D(g)+U(g)D(h)U(g)^*$. It is bounded if $\sup_g\norm{D(g)}<\infty$, and inner if $D(g)=B-U(g)BU(g)^*$ for some $B\in\cB(H)$. We now show that $T_\ell$ give rise to a non-inner bounded cocycle.

\begin{theorem}\label{thm:cocycle}
For each $\ell$, let $k_\ell$ and $T_\ell$ be obtained above, and put
\begin{equation*}
 H=\bigoplus_{\ell\ge1}\bigl(\ell^2(G)\otimes\C^{k_\ell}\bigr),\qquad
 U(g)=\bigoplus_{\ell\ge1}\bigl(\lambda(g)\otimes \one_{k_\ell}\bigr).
\end{equation*}
Then
\begin{equation}\label{eq:cocycle}
 D(g)=\bigoplus_{\ell\ge1}
 \left(T_\ell-(\lambda(g)\otimes \one_{k_\ell})T_\ell
                   (\lambda(g)^*\otimes \one_{k_\ell})\right)
\end{equation}
is a bounded non-inner operator cocycle for $U$, with $\sup_g\norm{D(g)}\le C_0$.
\end{theorem}
\begin{proof}
Write $U_\ell(g)=\lambda(g)\otimes \one_{k_\ell}$ and
$D_\ell(g)=T_\ell-U_\ell(g)T_\ell U_\ell(g)^*$. Proposition~\ref{prop:uniform} gives a uniformly bounded direct sum in \eqref{eq:cocycle}. Direct expansion yields
\[
 D_\ell(gh)=D_\ell(g)+U_\ell(g)D_\ell(h)U_\ell(g)^*,
\]
and hence the cocycle identity for $D$.

Suppose $D$ were implemented by $B\in\cB(H)$. Let $j_\ell:H_{k_\ell}\to H$ be the inclusion and set $B_\ell=j_\ell^*Bj_\ell$. Since the summand projections commute with $U(g)$, compression gives
\[
 D_\ell(g)=B_\ell-U_\ell(g)B_\ell U_\ell(g)^*,\qquad
 \norm{B_\ell}\le\norm{B}.
\]
It follows that $C_\ell=T_\ell-B_\ell\in RG\,\overline\otimes\,M_{k_\ell}(\C)$. Applying Lemma~\ref{lem:distance} to $\mathsf M_\ell=T_\ell+Q_\ell$ gives
\[
 \norm{\mathsf M_\ell}_2\le2C_0+2\norm{B_\ell}\le2C_0+2\norm{B}
 \qquad(\ell\ge1).
\]
This contradicts Proposition~\ref{prop:growth}. Thus $D$ is non-inner.
\end{proof}

\begin{proof}[Proof of the main theorem]
Let $U$ and $D$ be supplied by Theorem~\ref{thm:cocycle}. Use the standard triangular construction; see \cite{mo}*{\S\,2}:
\begin{equation*}
 \pi(g)=
 \begin{pmatrix}
 U(g)&D(g)U(g)\\
 0&U(g)
 \end{pmatrix}
 \quad\text{on }H\oplus H.
\end{equation*}
The cocycle identity gives $\pi(gh)=\pi(g)\pi(h)$, and
$\sup_g\norm{\pi(g)}\le1+\sup_g\norm{D(g)}\le1+C_0<13$.
If $\pi$ were unitarisable, the invariant subspace $H\oplus0$ would have an invariant complement, obtained by taking its orthogonal complement in an equivalent invariant Hilbert space inner product. The corresponding bounded projection would have the form
\[
 P=\begin{pmatrix}\one&-B\\0&0\end{pmatrix}
 \qquad(B\in\cB(H))
\]
and commute with every $\pi(g)$. Comparing the upper-right entries gives
\[
 D(g)U(g)-BU(g)=-U(g)B,
 \qquad D(g)=B-U(g)BU(g)^*.
\]
This contradicts the non-innerness of $D$. Thus $\pi$ is a uniformly bounded nonunitarisable representation of $G$.
\end{proof}

We are indebted to Alon Dogon for pointing out that the same construction also proves that $G$ is not deformation rigid in the sense of \cite{bot}*{Section 4}. The precise mechanism is that the cocycle we construct is a sum of inner ones, and we isolate it here.

\begin{theorem}\label{thm:direct-sum}
Let $U_n:G\to\cU(H_n)$ be unitary representations and let $b_n$ be a uniformly bounded family of inner cocycles for $\Ad U_n$ implemented by $T_n\in\cB(H_n)$. Set
\[
H=\bigoplus_nH_n,\quad U=\bigoplus_nU_n,\quad b(g)=\bigoplus_nb_n(g)
\]
and suppose that $b$ is not inner. Then there are unitary representations $\sigma_j$ on $H$, each conjugate to $U$, such that
\[
 d_\infty(\sigma_j,U)\coloneqq \sup_g\norm{\sigma_j(g)-U(g)}\longrightarrow0,
\]
but for every $V\in\cU(H)$ with $VUV^*=\sigma_j$ we have $\norm{V-\one}\ge\frac18$. In particular, $U$ is not strongly rigid and $G$ is not deformation rigid in the sense of \cite{bot}*{Section 4}.
\end{theorem}


\begin{proof}
Put $M_n=U_n(G)'$, $M= U(G)'$ and $C=\sup_{n,g}\|b_n(g)\|<\infty$. First observe that $b$ is inner if and only if \(\sup_n\dist(T_n,M_n)<\infty\). Indeed, compression to $H_n$ of a bounded element $B$ which implements $b$ gives
$T_n-B_{nn}\in M_n$, so $\dist(T_n,M_n)\le\norm{B}$. Conversely, a common
bound on these distances allows choices $C_n\in M_n$ with
$\sup_n\norm{T_n-C_n}<\infty$; then $\bigoplus_n(T_n-C_n)$ implements $b$.

At least one of the self-adjoint-valued cocycles $\operatorname{Re}b$ and
$\operatorname{Im}b$ is non-inner. Replacing $b$ by that cocycle leaves $U$
unchanged, preserves the bound $C$, and allows all $T_n$ to be self-adjoint.
Since the distances to choose blocks $n_j$ such that
$d_j:=\dist(T_{n_j},M_{n_j})\ge j$. Choose self-adjoint
$C_j\in M_{n_j}$ with $\norm{T_{n_j}-C_j}\le2d_j$.
Let $A_j$ act as $(T_{n_j}-C_j)/(4d_j)$ on $H_{n_j}$ and as zero on the
other summands. We now have
\begin{equation*}
 A_j=A_j^*,\qquad \norm{A_j}\le\frac12,\qquad
 \dist(A_j,M)=\frac14,\qquad
 \sup_g\norm{[A_j,U(g)]}\le\frac{C}{4d_j}.
\end{equation*}
The distance equality follows by compression to $H_{n_j}$ for the lower
bound and by block-diagonal approximants for the upper bound.

Set $W_j=e^{iA_j}$ and $\sigma_j=W_jUW_j^*$. Integrating the derivative of
$e^{itA_j}U(g)e^{-itA_j}$ gives
\begin{equation*}
 d_\infty(\sigma_j,U)\le\sup_g\norm{[A_j,U(g)]}
 \le\frac{C}{4d_j}\longrightarrow0.
\end{equation*}
The scalar estimate $|e^{ix}-1-ix|\le x^2/2$, applied by functional calculus,
gives
\begin{equation*}
 \dist(W_j,M)\ge\dist(\one+iA_j,M)-\norm{e^{iA_j}-\one-iA_j}
 \ge\frac14-\frac12\norm{A_j}^2\ge\frac18.
\end{equation*}
Finally, if $VUV^*=\sigma_j$, then $Z=W_j^*V\in\cU(M)$ and
\begin{equation*}
 \norm{V-\one}=\norm{W_j-Z^*}\ge\dist(W_j,M)\ge\frac18.
\end{equation*}
\end{proof}

\end{document}